\documentclass[11pt,reqno,oneside]{amsart}

\usepackage{amsmath,amssymb,amsthm}
\usepackage{graphicx}
\usepackage{mathtools}
\usepackage{tikz}

\usepackage[
a4paper,
hmargin={2.54cm,2.54cm},
vmargin={3.175cm,3.175cm},
headheight=15pt
]{geometry}

\usepackage[
backend=biber,
style=numeric,
sorting=nyt,
maxbibnames=99
]{biblatex}
\usepackage{fancyhdr}
\usepackage{hyperref}
\hypersetup{colorlinks=true}

\newtheorem{theorem}{Theorem}[section]
\newtheorem{proposition}{Proposition}[section]
\newtheorem{lemma}{Lemma}[section]
\newtheorem{definition}{Definition}[section]
\newtheorem{example}{Example}[section]
\newtheorem{remark}{Remark}[section]
\newtheorem{corollary}{Corollary}[section]
\newtheorem*{claim}{Claim}

\begin{document}


    
	\title{On the prescribed Ricci-Foster curvature flow on graphs}
	\author{Wenhuang Chen}
    \address{School of Mathematical Sciences, Fudan University, Shanghai 200433, China}
\email{1518101137@qq.com}
    \author{Bobo Hua}
\address{School of Mathematical Sciences, LMNS, Fudan University,
Shanghai 200433, China}
\email{bobohua@fudan.edu.cn}
\date{}
	\begin{abstract}
    The Ricci-Foster curvature, introduced by Dawkins et al. \cite{DawkinsEtAl}, is defined in terms of the effective resistance of a network. In this paper, we introduce a prescribed Ricci-Foster curvature flow and establish its convergence whenever the prescribed curvature is attainable. The key ingredient is to realize the flow as the negative gradient flow of a convex functional.
	\end{abstract}

	\maketitle
	
	\noindent\textbf{Keywords:} prescribed curvature flow; relative resistance; spanning-tree polytope
	\section{Introduction}

    The Ricci flow of Hamilton \cite{Hamilton} deforms a
    Riemannian metric in the direction of its Ricci curvature
    and has become one of the most powerful tools in geometric
    analysis, most notably through Perelman's resolution of
    the Poincar\'e and geometrization conjectures
    \cite{Perelman1, Perelman2}.
    This success has motivated extensive research on discrete
    analogues of curvature and curvature flows on graphs.
    Prominent examples include the combinatorial Ricci flow
    of Chow--Luo \cite{ChowLuo}, the Ollivier
    (Lin--Lu--Yau) curvature and its associated flows
    \cite{Ollivier, LinLuYau, LinLiu, HuaLinLiu},
    Forman's combinatorial curvature \cite{Forman},
    and the Bakry--\'Emery flow \cite{HuaLinWang}.
    The nonlinear dependence of these curvatures on the
    weights, together with the possible absence of a convex
    gradient-flow structure, often makes the long-time
    behavior of the associated flows difficult to analyze.
    This motivates the study of graph curvatures that give
    rise to a natural variational structure.
    
    The curvature studied in this paper is rooted in a
    classical object, the effective resistance, which connects
    electrical-network theory, matroid base polytopes,
    random walks, and random spanning trees
    \cite{Kirchhoff, DoyleSnell, BLPS, LyonsPeres, Barlow}.
    For an edge $e=(i,j)$ of a weighted graph $(G,c)$ with conductance $c\in \mathbb{R}^E_{>0}$,
    the \emph{relative resistance} $r_e=c_e\,\omega_e$
    is the conductance-weighted effective resistance, where $\omega_e$ is the effective resistance of $e$.
    In the theory of random spanning trees, $r_e$ is the
    marginal probability that the edge $e$ belongs to a
    random spanning tree under the weighted spanning-tree
    distribution $\mu_c$:
    \begin{equation}\label{eq:relative-resistance}
        r_e=\mu_c(T\in\mathcal T(G):e\in T)
        =\frac{\sum_{T\in\mathcal T(G):e\in T}
        \prod_{t\in T}c_t}
        {\sum_{T\in\mathcal T(G)}\prod_{t\in T}c_t},
    \end{equation}
    where $\mathcal T(G)$ denotes the set of all spanning
    trees of $G$.
    
    Curvature notions based on effective resistance have
    received increasing attention in recent years, both
    in discrete geometry and in network science.
    Devriendt and Lambiotte \cite{DevriendtLambiotte}
    introduced resistance-based curvatures on vertices
    and edges, revealing connections between electrical
    network theory and discrete curvature.
    Devriendt, Ottolini, and Steinerberger
    \cite{DevriendtOttoliniSteinerberger} subsequently
    studied a related vertex curvature defined through
    the effective resistance matrix and established
    geometric results, including diameter bounds under
    positive curvature assumptions.

    
    The study of resistance curvature has also revealed
    close connections with combinatorial optimization
    and polyhedral theory.
    Devriendt \cite{Devriendt} established a combinatorial
    characterization of graphs admitting nonnegative
    resistance curvature, characterized the attainable
    relative resistances in terms of the spanning-tree
    polytope via Birch's theorem, and described a
    multiplicative scaling algorithm for recovering edge
    weights from prescribed relative resistances. See recent developments in Sun, Yang, and Xu \cite{SunYangXu} and Guo, Sun, and Yang
    \cite{GuoSunYang}.
    
    Alongside these theoretical developments, resistance
    curvature has emerged as a useful geometric tool
    for the analysis of complex networks.
    In a recent systematic study, Mondal, Vasu, Samal,
    and Jost \cite{MondalEtAl} compared resistance
    curvature and Steinerberger curvature with several
    established notions of discrete curvature, including
    Forman--Ricci, augmented Forman--Ricci, and
    Ollivier--Ricci curvatures, across a wide range of
    synthetic and real-world networks.
    Their results revealed strong positive correlations
    between resistance curvature and several discrete
    Ricci curvature measures in many of the networks
    considered, as well as the effectiveness of resistance
    curvature in identifying vertices that are critical
    to network connectivity and communication efficiency.
    These theoretical and computational developments
    highlight the significance of effective resistance
    as a geometric quantity and motivate further
    investigation of curvature flows based on effective
    resistance.
    
   Previous resistance curvatures are mostly vertex-based;
   here we turn to the edge-based resistance curvature. On a weighted graph $(G,c)$, Dawkins et al.
    \cite{DawkinsEtAl} introduced the
    \emph{Ricci--Foster curvature}, defined for each
    edge $e=(i,j)\in E$ by
    \[
        K_e=K_{ij}
        =\frac{1}{\deg_i}+\frac{1}{\deg_j}-r_{ij}.
    \]
    They proposed a discrete analogue of the Ricci flow
    in which the positive conductances
    $c_e\in C^1([0,a])$, with $a>0$, evolve according to
    \begin{equation}\label{eq:preflow}
        \frac{d}{dt}\left(\frac{1}{c_e}\right)
        =-K_e,\quad \forall e\in E,
    \end{equation}
    and established several properties of the flow,
    including short-time existence and uniqueness.
    More recently, Onuchin et al. \cite{OnuchinEtAl}
    employed an iterative Ricci--Foster curvature flow
    combined with edge pruning for community detection
    in complex networks.
    Despite these theoretical and computational
    developments, the long-time behavior of
    Ricci--Foster curvature flows and the problem of
    realizing prescribed curvature profiles through
    such flows remain natural questions.
    
    In this paper, given a prescribed curvature
    $\bar K\in\mathbb R^E$, we introduce a modified
    Ricci--Foster curvature flow
    \[
        \frac{dc_e}{dt}=(K_e-\bar K_e)c_e,
        \quad \forall e\in E.
    \]
    By introducing the logarithmic weights $u_e=\ln c_e$,
    the above flow can be written as
    \begin{equation}\label{eq:intro-flow}
        \frac{du_e}{dt}=K_e-\bar K_e,
        \quad \forall e\in E.
    \end{equation}
    
    Since the relative resistance $r_{ij}$, and hence
    the curvature $K_{ij}$, depends on the conductances
    of the entire graph, the curvature considered here
    is inherently global rather than local.
    By Foster's theorem, it satisfies the Gauss--Bonnet
    normalization $\sum_e K_e=1$.
    A natural inverse problem is therefore to determine
    which prescribed curvature profiles $\bar K$ can be
    realized by positive conductances and to recover
    such conductances through the flow
    \eqref{eq:intro-flow}.
    
    The key feature of the prescribed flow
    \eqref{eq:intro-flow} is that it admits a convex
    gradient-flow structure in the logarithmic variables,
    which makes its long-time behavior amenable to
    variational analysis.
    Let
    \[
        H(u)=\ln\sum_{T\in\mathcal T(G)}
        \prod_{t\in T}e^{u_t}
    \]
    be the log-partition function of the spanning-tree
    model.
    Then $r=\nabla H$, and $H$ is convex.
    Consequently, the flow can be written as
    \[
        \dot u=K-\bar K=-\nabla\bar H(u),
        \qquad
        \bar H(u)=H(u)-\sum_e\bar r_eu_e,
    \]
    where
    \[
        \bar r_e=\frac{1}{\deg_i}
        +\frac{1}{\deg_j}-\bar K_e,
        \qquad e=(i,j)\in E.
    \]
    Thus, the prescribed Ricci--Foster curvature flow
    is precisely the negative gradient flow of the
    convex functional $\bar H$.
    This variational structure is the main ingredient
    in our analysis of attainability and exponential
    convergence, both for the full flow and for its
    frozen-edge variant.
    
    Let $G=(V,E)$ be a finite connected graph. We say that $G$
    is \emph{biconnected} if $G-v$ is connected for every $v\in V$.
    A \emph{biconnected component} of $G$ is a maximal biconnected
    subgraph. An edge is called a bridge if it does not lie on any cycle. In particular, a bridge together with its endpoints
    constitutes a biconnected component.
    Every connected graph admits a decomposition into biconnected
    components, in which each edge belongs to exactly one component
    and any two distinct components share at most one vertex. The spanning tree representation \eqref{eq:relative-resistance}
    implies that $r_e=1$ if and only if $e$ is a bridge.
    Moreover, since every spanning tree of $G$ is uniquely obtained
    as the union of spanning trees of its biconnected components,
    the value of $r_e$ depends only on the conductances within
    the biconnected component containing $e$.
    Thus, the flow decouples into independent flows on the
    biconnected components, while the conductances of bridges
    remain constant whenever the prescribed curvature is
    attainable.
    Therefore, for the analysis of the prescribed
    Ricci--Foster flow, it suffices to consider
    biconnected graphs.
	\begin{theorem}[Strict convexity of the log-partition]
		\label{thm:intro-convex}
		The log-partition function $H$ is convex, and on a
		biconnected graph it is strictly convex on the hyperplane
		$
		P=\left\{u\in\mathbb R^E:\sum_{e\in E}u_e=0\right\}.
		$
		Moreover, in this case, its Hessian $\nabla^2H$
		is the Laplacian matrix of a weighted graph with
		kernel $\operatorname{span}\{\mathbf 1\}$.
	\end{theorem}
	
	On finite graphs this convex structure yields a complete
	description of the flow. Let
	$B(G)=\operatorname{conv}\{\mathbf 1_T\}$ be the spanning-tree
	polytope.
	
	\begin{theorem}[Attainability and exponential convergence]
		\label{thm:intro-global}
		Let $G$ be biconnected and $\sum_e\bar K_e=1$.
		There exists a weight realizing $\bar K$ if and only if
		the associated relative resistance $\bar r$ lies in
		$\operatorname{ri}B(G)$. In this case, there exists a
		unique weight $u^*\in P$ realizing $\bar K$.
		For any initial weight $u(0)\in P$, the flow
		\eqref{eq:intro-flow} remains in $P$ and converges
		exponentially to $u^*$:
		\[
		\|u(t)-u^*\|^2
		\le e^{-2\gamma t}\,\|u(0)-u^*\|^2,
		\qquad \gamma>0.
		\]
	\end{theorem}
	
	The characterization of attainable targets by
	$\operatorname{ri}B(G)$ is the complete answer to the inverse
	problem: the prescribed curvature is realizable precisely
	when its associated relative resistance lies in the relative
	interior of the spanning-tree polytope.
	
	Curvature depends globally on the edge weights, in the sense
	that a change in the weight of a single edge may affect
	curvature throughout the graph. This global dependence
	motivates the study of curvature flows in which the weights
	of a prescribed subset of edges are held fixed while the
	remaining weights evolve. Unlike the full flow, the frozen-edge
	flow does not require normalization on $P$, since fixing at
	least one edge weight removes the invariance under translations
	along $\mathbf 1$.
	
	\begin{theorem}[Frozen-edge flow]\label{thm:intro-frozen}
		Let $G$ be biconnected, $\varnothing\neq F\subsetneq E$,
		$M=E\setminus F$, and freeze $u_f$ for $f\in F$.
		A target $\bar K\in\mathbb R^M$ is attainable if and
		only if the associated relative resistance $\bar r$
		lies in $\operatorname{ri}\pi_M(B(G))$, where $\pi_M$
		is the projection onto the $M$-coordinates.
		In this case, for any initial free weight
		$u_M(0)\in\mathbb R^M$, the frozen flow
		\[
		\frac{du_e}{dt}=K_e-\bar K_e,\quad e\in M;
		\qquad u_f(t)\equiv u_f(0),\quad f\in F,
		\]
		converges exponentially to the unique free weight
		$v^*\in\mathbb R^M$ realizing $\bar K$:
		\[
		\|u_M(t)-v^*\|^2
		\le e^{-2\gamma_M t}\,\|u_M(0)-v^*\|^2,
		\qquad \gamma_M>0.
		\]
	\end{theorem}
	With $\operatorname{ri}\pi_M(B(G))$ characterized by the strictly positive spanning-tree distributions, the
	reduced resistance map is a global diffeomorphism onto this set, properness being enforced by the
	concentration on exposed faces as the parameters diverge.
	
	We also discuss briefly the constant resistance curvature case. On regular graphs, the graphs of constant curvature are characterized by the density
	criterion
	\[
	\frac{|E(\Omega)|}{|\Omega|-1}\le\frac{|E|}{|V|-1}
	\qquad\text{for every }\Omega\subsetneq V\text{ with }2\le|\Omega|<|V| ;
	\] with equality only when $E(\Omega)$ is a union of the
	edge sets of biconnected components of $G$;
	see Proposition~\ref{prop:constant-r},
	which is the curvature counterpart of the constant-curvature criterion for the Lin--Lu--Yau
	flow \cite{LinLiu}.
	
	The paper is organized as follows. Section \ref{sec:prelim} introduces the background, and the log-partition function $H$. Section \ref{sec:curvature} introduces the
	Ricci--Foster curvature, establishes the strict convexity of $H$ on biconnected graphs, and studies the
	graphs of constant curvature. In Section \ref{sec:flow-finite} we study the prescribed Ricci-Foster flow and the
	frozen-edge flow, and prove their attainability and exponential convergence.

	\section{Preliminaries}\label{sec:prelim}
	
	Throughout this paper $G=(V,E)$ is a finite,
	connected, simple graph with at least two vertices. 
	A \emph{conductance} on $G$
	is a positive function $c=(c_e)_{e\in E}\in\mathbb R_{>0}^E$.
	A \emph{spanning tree} of $G$ is a connected acyclic spanning subgraph, identified
	with its edge set $T\subseteq E$; we denote by $\mathcal T(G)$ the set of all
	spanning trees. For an edge set $A\subseteq E$, let $\mathbf 1_A\in\{0,1\}^E$ be its incidence vector,
	with $(\mathbf 1_A)_e=\mathbf 1_{\{e\in A\}}$.
	
	\begin{definition}[Spanning-tree distribution and log-partition]\label{def:measure}
		For every $e\in E$, let $u_e=\ln c_e$. We define the \emph{log-partition function}
		\begin{equation}\label{eq:logpartition}
			H(u):=\ln\sum_{T\in\mathcal T(G)}e^{\langle u,\mathbf 1_T\rangle}
		\end{equation}
		and the \emph{weighted spanning-tree distribution} $\mu_c$ on $\mathcal T(G)$ by
		\begin{equation}\label{eq:measure}
			\mu_c(T):=\frac{e^{\langle u,\mathbf 1_T\rangle}}{\sum_{S\in\mathcal T(G)}e^{\langle u,\mathbf 1_S\rangle}}.
		\end{equation}
	\end{definition}
	
	For an edge $e=(i,j)\in E$, the \emph{relative resistance}
	of $e$ is defined by
	\[
	r_e:=c_e\,\omega_{ij},
	\]
	where $\omega_{ij}$ is the effective resistance between
	$i$ and $j$ in $(G,c)$.
	
	\begin{theorem}[Spanning-tree representation of relative
		resistance \cite{Gri10}]\label{thm:Relative Resistance}
		The relative resistance of an edge $e\in E$ satisfies
		\begin{equation}\label{eq:tree-rep}
			r_e=\frac{\sum_{T\ni e}\prod_{t\in T}c_t}
			{\sum_T\prod_{t\in T}c_t}
			=\mu_c(e\in T),
		\end{equation}
		that is, the probability that a random spanning tree
		contains $e$.
	\end{theorem}
	
	\begin{proposition}[Gradient representation]\label{prop:gradient}
		For every $e\in E$ let $u_e=\ln c_e$, then
		\[
		r_e(u)=\frac{\partial H}{\partial u_e}(u).
		\]
	\end{proposition}
	\begin{proof}
		Differentiating \eqref{eq:logpartition},
		\[
		\frac{\partial H}{\partial u_e}
		=\frac{\sum_{T\ni e}e^{\langle u,\mathbf 1_T\rangle}}{\sum_T e^{\langle u,\mathbf 1_T\rangle}}
		=\mu_c(e\in T)=r_e,
		\]
		the last equality being \eqref{eq:tree-rep}.
	\end{proof}
	
	\begin{theorem}[Foster's theorem \cite{Foster}]\label{thm:Foster}
		For a finite connected weighted graph,
		$
		\sum_{e\in E}r_e=|V|-1.
		$
	\end{theorem}
	
	We recall the variational characterization of the
	effective resistance. For vertices $i,j\in V$, the \emph{effective conductance} between $i$ and $j$ is
	\[
	S_{ij}:=\min\Bigl\{\ \sum_{f\in E}c_f\,(\psi_{f^+}-\psi_{f^-})^2:\ \psi(i)=1,\ \psi(j)=0\Bigr\},
	\]
	where $\psi_{f^+},\psi_{f^-}$ are the values of $\psi$ at the two endpoints of $f$; the
	\emph{effective resistance} is $\omega_{ij}:=\frac{1}{S_{ij}}$.
	
	\begin{theorem}[Finite-network identities\cite{DoyleSnell}]\label{lem:network}
		Let $e=(i,j)\in E$, and let $S_e$ be the effective conductance between $i$ and $j$ in the
		graph $G-e$. Let $\varphi$ be the unique function on $V$ with $\varphi(i)=1$, $\varphi(j)=0$
		attaining the minimum in the definition of $S_{e}$, and write
		$\nabla\varphi_f:=\varphi_{f^+}-\varphi_{f^-}$. Then
		\begin{enumerate}
			\item[(a)] $\omega_{ij}=1/(c_e+S_e)$, hence $r_e=c_e/(c_e+S_e)$ and $S_e$ is independent of $c_e$;
			\item[(b)] $\displaystyle S_e=\min_{\psi}
			\sum_{f\in E\setminus\{e\}}c_f(\nabla\psi_f)^2
			=\sum_{f\in E\setminus\{e\}}c_f(\nabla\varphi_f)^2$;
			\item[(c)]$\dfrac{\partial S_e}{\partial c_f}=(\nabla\varphi_f)^2\ge0$ for $f\neq e$.
		\end{enumerate}
	\end{theorem}
	
	\begin{proposition}[Laplacian structure of the Hessian]\label{prop:H-laplacian}
		Write $H_{ef}(u):=\dfrac{\partial^2H}{\partial u_e\,\partial u_f}(u)$. Then for every $e\in E$:
		\begin{enumerate}
			\item[(i)] $H_{ef}=H_{fe}$;
			\item[(ii)] $H_{ee}=r_e(1-r_e)\in[0,\frac14]$, which equals 0 if and only if 
			$e$ is a bridge;
			\item[(iii)] $H_{ef}\le0$ for $f\neq e$;
			\item[(iv)] $\textstyle\sum_{f\in E}H_{ef}=0$ and
			$\textstyle\sum_{f\in E}|H_{ef}|=2r_e(1-r_e)\le\frac{1}{2}$.
		\end{enumerate}
	\end{proposition}
	\begin{proof}
		(i) is symmetry of the Hessian. Fix $e$ and use $r_e=c_e/(c_e+S_e)$
		(Theorem~\ref{lem:network}(a)) with the chain rule. By Theorem~\ref{lem:network}(c),
		\[
		\frac{\partial r_e}{\partial u_e}
		=c_e\frac{\partial}{\partial c_e}\frac{c_e}{c_e+S_e}
		=\frac{c_eS_e}{(c_e+S_e)^2}=r_e(1-r_e),
		\]
		which is (ii). For $f\neq e$,
		\begin{equation}\label{eq:drf}
			\frac{\partial r_e}{\partial u_f}
			=c_f\frac{\partial}{\partial c_f}\frac{c_e}{c_e+S_e}
			=-\frac{c_ec_f}{(c_e+S_e)^2}\frac{\partial S_e}{\partial c_f}
			=-\frac{c_ec_f\,(\nabla\varphi_f)^2}{(c_e+S_e)^2}\le0,
		\end{equation}
		which is (iii). By Theorem~\ref{lem:network}(b),
		$\sum_{f\neq e}c_f(\nabla\varphi_f)^2=S_e$; summing \eqref{eq:drf} over $f\neq e$ therefore gives
		\begin{equation}\label{eq:sumabs}
			\sum_{f\neq e}\Bigl|\frac{\partial r_e}{\partial u_f}\Bigr|
			=\frac{c_e}{(c_e+S_e)^2}\sum_{f\neq e}c_f(\nabla\varphi_f)^2
			=\frac{c_eS_e}{(c_e+S_e)^2}=r_e(1-r_e)=H_{ee}.
		\end{equation}
		Since $H_{ef}=\dfrac{\partial r_e}{\partial u_f}$ and $H_{ef}\le0$ for $f\neq e$ by \eqref{eq:drf},
		\eqref{eq:sumabs} gives $\textstyle\sum_{f\neq e}|H_{ef}|=H_{ee}$. Hence
		\[
		\sum_{f\in E}H_{ef}=H_{ee}-\sum_{f\neq e}|H_{ef}|=0
		\qquad\text{and}\qquad
		\sum_{f\in E}|H_{ef}|=H_{ee}+\sum_{f\neq e}|H_{ef}|=2r_e(1-r_e)\le\frac{1}{2},
		\]
		which is (iv).
	\end{proof}
	
	\begin{remark}[Strictness of the signs]\label{rem:strict-signs}
		For any non-bridge edge $e$, one has $0<r_e<1$, so the
		diagonal derivative
		$\partial r_e/\partial u_e=r_e(1-r_e)>0$
		is always strict for finite positive conductances.
		In particular, this holds for every edge of a biconnected
		graph with at least three vertices. For a bridge $e$,
		one has $r_e=1$ and $\partial r_e/\partial u_e=0$.
		
		By contrast, for a non-bridge edge $e$ and $f\neq e$,
		the off-diagonal sign is strict if and only if the
		unit-voltage potential $\varphi^{(e)}$ on $G-e$ has
		nonzero difference across $f$:
		\[
		\frac{\partial r_e}{\partial u_f}<0
		\quad\Longleftrightarrow\quad
		\nabla\varphi^{(e)}_f\neq0.
		\]
		More precisely, by the transfer-current theorem
		\cite{BurtonPemantle}, for distinct edges $e$ and $f$,
		\[
		\frac{\partial r_e}{\partial u_f}
		=-Y_{ef}Y_{fe}
		=-\frac{c_e}{c_f}Y_{ef}^{2}
		\leq0,
		\]
		where $Y_{ef}=c_f\nabla\psi^{(e)}_f$ is the transfer
		current across $f$, and $\psi^{(e)}$ is the potential
		induced by a unit current between the endpoints of
		$e$ in the full graph $G$.
		
		Writing $e=(u,v)$ and $f=(x,y)$, and letting
		$\omega(p,q)$ denote the effective resistance between
		vertices $p,q$, the transfer-impedance formula
		\cite{BurtonPemantle} implies that the off-diagonal
		derivative vanishes if and only if
		\[
		\omega(u,x)+\omega(v,y)
		=\omega(u,y)+\omega(v,x).
		\]
		In the harmonic embedding
		$\mathbf h:V\to\mathbb R^{|V|-1}$ characterized by
		$\omega(p,q)=\lVert\mathbf h_p-\mathbf h_q\rVert^{2}$
		\cite{KleinRandic}, the same condition is equivalent
		to the orthogonality
		\[
		\mathbf h_u-\mathbf h_v
		\ \perp\
		\mathbf h_x-\mathbf h_y.
		\]
	\end{remark}
	
	\begin{example}[Equipotential edges in $K_4$]\label{ex:K4-equipotential}
		Let $G=K_4$ with all weights $1$, and take $e=(1,2)$,
		$f=(3,4)$. By symmetry, the transposition
		$3\leftrightarrow4$ fixes both endpoints of $e$, so the
		unit-voltage potential $\varphi^{(e)}$ on $G-e$ is
		symmetric in $3,4$ and flat across $f$,
		\[
		\nabla\varphi^{(e)}_f
		=\varphi^{(e)}(3)-\varphi^{(e)}(4)=0.
		\]
		Consequently, the unit-current potential $\psi^{(e)}$
		on $G$ also has zero potential difference across $f$,
		and hence the transfer current
		$Y_{ef}=c_f\nabla\psi^{(e)}_f$ vanishes. Therefore,
		\[
		\frac{\partial r_e}{\partial u_f}
		=-Y_{ef}Y_{fe}=0.
		\]
		Geometrically, the harmonic embedding of $K_4$ is
		a regular tetrahedron, and $e,f$ are opposite edges;
		opposite edges of a regular tetrahedron are perpendicular,
		$\mathbf h_1-\mathbf h_2\perp\mathbf h_3-\mathbf h_4$,
		which again gives $Y_{ef}=0$.
	\end{example}
	
	\begin{theorem}[Characterization of relative resistances
		{\cite[Theorem 2.10 and Corollary 2.14]{Devriendt}}]
		\label{thm:characterization}
		For a vector $r\in\mathbb R^E$, the following are equivalent:
		\begin{enumerate}
			\item[(i)] $r$ is the vector of relative resistances
			associated with some positive conductances on $G$;
			
			\item[(ii)] $r$ lies in the relative interior of the
			spanning-tree polytope
			\[
			B(G)=\operatorname{conv}
			\{\mathbf 1_T:\ T\ \text{is a spanning tree of }G\},
			\]
			i.e.\ $r$ is a convex combination of the incidence
			vectors $\mathbf 1_T$ of all spanning trees of $G$,
			with strictly positive coefficients;
			
			\item[(iii)] writing $c(A)$ for the number of connected
			components of $(V,A)$, the inequalities
			\begin{equation}\label{eq:rel-resist-char}
				0\ \le\ \sum_{e\in A}r_e\ \le\ |V|-c(A)
				\qquad\text{for all }A\subseteq E
			\end{equation}
			hold, with equality in the upper bound if and only if
			$A$ is a union of the edge sets of biconnected components
			of $G$ (possibly none or all), and equality in the lower
			bound if and only if $A=\varnothing$.
		\end{enumerate}
	\end{theorem}
	To prepare the coercivity and properness arguments of Section~\ref{sec:flow-finite}, we record here
	the behavior of the log-partition at infinity.
	\begin{lemma}[Recession and concentration of the log-partition]\label{lem:softmax}
		Let $G=(V,E)$ be a finite connected graph, $H$ its log-partition function \eqref{eq:logpartition},
		and $\mu_c$ the spanning-tree distribution \eqref{eq:measure}. Put
		\[
		r(u)=\nabla H(u)=\sum_{T\in\mathcal T(G)}\mu_c(T)\,\mathbf 1_T .
		\]
		Then:
		\begin{enumerate}
			\item[(i)] for every $v\in\mathbb R^E$,
			\[
			\lim_{\alpha\to+\infty}\frac{H(\alpha v)}{\alpha}=\max_T\langle v,\mathbf 1_T\rangle ,
			\qquad
			\lim_{\alpha\to-\infty}\frac{H(\alpha v)}{\alpha}=\min_T\langle v,\mathbf 1_T\rangle ;
			\]
			equivalently, the recession function $H^{\infty}(v)=\max\limits_T\langle v,\mathbf 1_T\rangle$ is the
			support function of $B(G)=\operatorname{conv}\{\mathbf 1_T:T\in\mathcal T(G)\}$;
			\item[(ii)] fix $w\in\mathbb R^E\setminus\{0\}$, put $m:=\max\limits_T\langle w,\mathbf 1_T\rangle$ and set
			$\mathcal T_w:=\{T:\langle w,\mathbf 1_T\rangle=m\}$. If $u^{(n)}=t_n w+z_n$ with $t_n\to\infty$
			and $\lVert z_n\rVert=o(t_n)$, then $\mu_{u^{(n)}}(T)\to0$ for every $T\notin\mathcal T_w$, and
			every accumulation point of $r(u^{(n)})$ lies in
			$\operatorname{conv}\{\mathbf 1_T:T\in\mathcal T_w\}$, the face of $B(G)$ exposed by $w$.
		\end{enumerate}
	\end{lemma}
	\begin{proof}
		\emph{(i).} For $\alpha>0$, the log-sum-exp
		inequality gives
		\[
		\max_T\langle v,\mathbf 1_T\rangle
		\le \frac1\alpha H(\alpha v)
		\le \max_T\langle v,\mathbf 1_T\rangle
		+\frac1\alpha\ln|\mathcal T(G)|.
		\]
		Consequently,
		\[
		\lim_{\alpha\to+\infty}
		\frac{H(\alpha v)}{\alpha}
		=\max_T\langle v,\mathbf 1_T\rangle.
		\]
		The $\alpha\to-\infty$ case follows by applying
		the same bound to $-v$.
		
		\emph{(ii).} If $\mathcal T_w=\mathcal T(G)$, the assertion is trivial. Otherwise, since
		$\mathcal T(G)$ is finite, there exists $\delta>0$ such that
		\[
		\langle w,\mathbf 1_T\rangle-m\le-\delta,
		\qquad T\notin\mathcal T_w.
		\]
		Fix any $S_0\in\mathcal T_w$. For every $T\notin\mathcal T_w$, we have
		\begin{equation}\label{eq:ratio}
			\frac{\mu_{u^{(n)}}(T)}{\mu_{u^{(n)}}(S_0)}
			=
			e^{t_n(\langle w,\mathbf 1_T\rangle-m)
				+\langle z_n,\mathbf 1_T-\mathbf 1_{S_0}\rangle}.
		\end{equation}
		Moreover,
		\[
		\left|\langle z_n,\mathbf 1_T-\mathbf 1_{S_0}\rangle\right|
		\leq
		\|z_n\|_\infty
		\|\mathbf 1_T-\mathbf 1_{S_0}\|_1
		\leq |E|\|z_n\|_\infty
		=O(\|z_n\|)=o(t_n).
		\]
		Consequently, uniformly over $T\notin\mathcal T_w$, \eqref{eq:ratio} gives
		\[
		\frac{\mu_{u^{(n)}}(T)}{\mu_{u^{(n)}}(S_0)}
		\leq e^{-\delta t_n+o(t_n)}
		\longrightarrow 0.
		\]
		Since $\mu_{u^{(n)}}(S_0)\leq 1$, it follows that
		\[
		\mu_{u^{(n)}}(T)\longrightarrow 0,
		\qquad T\notin\mathcal T_w.
		\]
		In particular, since $\mathcal T(G)$ is finite,
		\[
		\sum_{T\in\mathcal T_w}\mu_{u^{(n)}}(T)
		\longrightarrow 1.
		\]
		Writing $q_n:=\sum_{T\notin\mathcal T_w}\mu_{u^{(n)}}(T)$, we obtain $q_n\to0$ and hence
		\[
		r(u^{(n)})
		=
		\sum_{T\in\mathcal T_w}\mu_{u^{(n)}}(T)\mathbf 1_T
		+o(1).
		\]
		Now, since $\mathcal T_w$ is finite, every subsequence of $r(u^{(n)})$ has a further subsequence along
		which all the coefficients $\mu_{u^{(n)}}(T)$, $T\in\mathcal T_w$, converge; their limits are nonnegative
		and sum to $1$. Therefore every accumulation point of $r(u^{(n)})$ belongs to
		$\operatorname{conv}\{\mathbf 1_T:T\in\mathcal T_w\}$, which is precisely the face of $B(G)$ exposed
		by $w$.
	\end{proof}
	
	\section{The Ricci--Foster curvature}\label{sec:curvature}
	
	The relative resistance $r$ studied in Section~\ref{sec:prelim} is the gradient of the log-partition
	function $H$, whose Hessian $\nabla^2H$ is a graph Laplacian. This section introduces an edge curvature
	built from $r$ and inheriting this structure: the \emph{Ricci--Foster curvature}. We work throughout in the logarithmic weight $u_e=\ln c_e$, so that the change of variable connects derivatives in the log
	weights to those in the conductances $c$.
	
	\begin{definition}[Ricci--Foster curvature\cite{DawkinsEtAl}]\label{def:Ricci--Foster curvature}
		Let $(G,c)$ be a finite connected weighted graph. The Ricci--Foster curvature of $e=(i,j)$ is
		\[
		K_{ij}=\frac{1}{\deg_i}+\frac{1}{\deg_j}-r_{ij},
		\]
		where $\deg$ is the combinatorial degree and $r_{ij}$ is the relative resistance of $e_{ij}$.
	\end{definition}
	
	The following identity is an immediate consequence of Foster's theorem (Theorem~\ref{thm:Foster}).
	
	\begin{proposition}[Gauss--Bonnet type identity]\label{prop:Ke-bound}
		For a finite connected weighted graph, $\displaystyle\sum_{e\in E}K_e=1$.
	\end{proposition}
	\begin{proposition}\label{prop:K-sym}
		Let $u_e=\ln c_e$, for any $e,f\in E$, $\dfrac{\partial K_e}{\partial u_f}=\dfrac{\partial K_f}{\partial u_e}$.
	\end{proposition}
	\begin{proof}
		Since $\partial K_e/\partial u_f=-\partial r_e/\partial u_f
		=-H_{ef}$, by Proposition \ref{prop:H-laplacian}(i), $H_{ef}=H_{fe}$.
	\end{proof}
	
	\begin{proposition}[signs]\label{prop:der-Ke}
		For the Ricci--Foster curvature:
		\begin{itemize}
			\item[(i)] $\dfrac{\partial K_e}{\partial u_e}\le0$;
			\item[(ii)] $\dfrac{\partial K_e}{\partial u_f}\ge0$ for $e\ne f$.
		\end{itemize}
	\end{proposition}
	\begin{proof}
		Immediate from Proposition \ref{prop:H-laplacian} (ii)--(iii) and $\partial K_e/\partial u_f
		=-\partial r_e/\partial u_f$. The Laplacian structure is therefore carried by
		$\partial r/\partial u=\nabla^2H$, whereas
		$\partial K/\partial u=-\nabla^2H$.
	\end{proof}
	\subsection{Convexity on biconnected graphs}\label{subsec:convexity}
	
	The analytic behavior of the curvature rests on a single convex structure. Since the degree terms in
	the curvature are independent of the weights, the curvature inherits the structure of the
	relative resistance, which is the gradient of a convex log-partition function with graph-Laplacian
	Hessian. 
	
	\begin{lemma}[Edge exchange]\label{lem:edge-exchange}
		If $G$ is biconnected, then for any two distinct
		edges $g,h\in E$, there exist spanning trees $T$ and $T'$
		such that
		\[
		\mathbf 1_{T'}-\mathbf 1_T=\mathbf e_g-\mathbf e_h.
		\]
	\end{lemma}
	\begin{proof}
		By Whitney's theorem, any two distinct edges of a
		biconnected graph lie on a common cycle.
		Let $C$ be such a cycle containing both $g$ and $h$.
		Extend the path $C\setminus\{g\}$ to a spanning tree $T$.
		Then $h\in T$ and $g\notin T$.
		Adding $g$ to $T$ creates the unique cycle $C$.
		Since $h\in C$, the graph
		\[
		T'=(T\setminus\{h\})\cup\{g\}
		\]
		is a spanning tree satisfying
		\[
		\mathbf 1_{T'}-\mathbf 1_T=\mathbf e_g-\mathbf e_h.
		\]
	\end{proof}
	
	\begin{theorem}[Convexity]\label{thm:H-convex}
		$H$ is convex on $\mathbb R^E$ and $\nabla^2H\succeq0$. If $G$ is biconnected, then
		$\ker\nabla^2H=\operatorname{span}\{\mathbf 1\}$ and $H$ is strictly convex on the hyperplane
		\[
		\displaystyle P=\bigl\{u\in\mathbb R^E:\textstyle\sum_{e}u_e=0\bigr\}.
		\]
		Consequently, $\nabla^2H$ is the Laplacian matrix of a weighted graph.
	\end{theorem}
	\begin{proof}
		By Proposition~\ref{prop:H-laplacian}, $\nabla^2H$ is the Laplacian matrix of a weighted graph, hence
		$\nabla^2H\succeq0$ and $H$ is convex.
		
		It remains to determine the kernel when $G$
		is biconnected. For $f:\mathcal T(G)\to\mathbb R$ define
		\[
		\operatorname{Var}_{\mu_c}(f)
		:=\sum_T f(T)^2\mu_c(T)-\Bigl(\sum_T f(T)\mu_c(T)\Bigr)^2\ \ge\ 0,
		\]
		which vanishes iff $f$ is constant on $\mathcal T(G)$. Since $t\mapsto H(u+tv)-H(u)$ is the log-moment
		generating function of
		$X_T=\langle\mathbf 1_T,v\rangle$ under $\mu_c$,
		\begin{equation}\label{eq:variance}
			v^{\top}\nabla^2H(u)v=\frac{d^2}{dt^2}H(u+tv)\Big|_{t=0}=\operatorname{Var}_{\mu_c}(X_T)\ \ge\ 0,
		\end{equation}
		with equality iff $\langle\mathbf 1_T,v\rangle$ is constant over $T\in\mathcal T(G)$, equivalently iff
		$v\perp(\mathbf 1_T-\mathbf 1_{T'})$ for all $T,T'\in\mathcal T(G)$.
		
		\begin{claim}\label{claim:span}
			If $G$ is biconnected, then the set of all pairwise differences of tree incidence vectors
			$
			\{\,\mathbf 1_T-\mathbf 1_{T'}:\ T,T'\in\mathcal T(G)\,\}
			$
			spans the hyperplane $P=\bigl\{u\in\mathbb R^E:\textstyle\sum_{e}u_e=0\bigr\}$.
		\end{claim}
		\begin{proof}[Proof of Claim]
			\emph{The inclusion $\subseteq$.} Every tree has $|V|-1$ edges, so
			$\sum_e(\mathbf 1_T-\mathbf 1_{T'})_e=(|V|-1)-(|V|-1)=0$.
			
			\emph{The inclusion $\supseteq$.} It suffices to realize each generator $\mathbf e_g-\mathbf e_h$ of
			$P$ as a difference of two spanning trees, which is exactly
			Lemma~\ref{lem:edge-exchange}. Hence the differences span $P$.
		\end{proof}
		
		The differences $\mathbf 1_T-\mathbf 1_{T'}$ span $P$ by Claim, and the orthogonal
		complement of $P$ is $\operatorname{span}\{\mathbf 1\}$; hence $v\perp(\mathbf 1_T-\mathbf 1_{T'})$ for
		all $T,T'$ if and only if $v\in\operatorname{span}\{\mathbf 1\}$. Therefore, by \eqref{eq:variance},
		$v^{\top}\nabla^2H(u)v=0$ iff $v\in\operatorname{span}\{\mathbf 1\}$, so
		$\ker\nabla^2H=\operatorname{span}\{\mathbf 1\}$. Since $P\cap\operatorname{span}\{\mathbf 1\}=\{0\}$,
		\eqref{eq:variance} gives $v^{\top}\nabla^2H(u)v>0$ for every $v\in P\setminus\{0\}$ and every $u$;
		hence $H$ is strictly convex on $P$.
	\end{proof}

	\begin{proposition}[Injectivity of the relative-resistance map]\label{prop:injective}
		If $G$ is biconnected, the map $u\mapsto K(u)$ restricted to the hypersurface
		$P=\{u\in\mathbb R^E:\textstyle\sum_e u_e=0\}$ is injective.
	\end{proposition}
	
	\begin{proof}
		Firstly, $\nabla H$ is invariant under the translation $u\mapsto u+t\mathbf 1$,
		\[
		H(u+t\mathbf 1)=\ln\sum_{T}e^{\langle u,\mathbf 1_T\rangle+t\,|T|}
		=H(u)+t\,(|V|-1).
		\]
		
		If $K(u)=K(\tilde u)$ then $r(u)=r(\tilde u)$, i.e.\ $\nabla H(u)=\nabla H(\tilde u)$
		(Proposition~\ref{prop:gradient}). Replacing $u,\tilde u$ by their translates in $P$,
		\[
		u':=u-\frac{\sum_e u_e}{|E|}\mathbf 1,\qquad
		\tilde u':=\tilde u-\frac{\sum_e \tilde u_e}{|E|}\mathbf 1,
		\]
		we have $\nabla H(u')=\nabla H(\tilde u')$ with
		$u',\tilde u'\in P$. Since $H$ is strictly convex on $P$ (Theorem~\ref{thm:H-convex}), its
		gradient is injective on $P$, hence $u'=\tilde u'$, and therefore
		\[
		u-\tilde u
		=\Bigl(\frac{\sum_e u_e}{|E|}-\frac{\sum_e \tilde u_e}{|E|}\Bigr)\mathbf 1
		\in\operatorname{span}\{\mathbf 1\},
		\]
		i.e.\ $c_e=e^{u_e}=e^{\lambda}e^{\tilde u_e}=e^{\lambda}\,\tilde c_e$ with
		$\lambda=\frac1{|E|}\sum_e(u_e-\tilde u_e)$. Finally, if $u,\tilde u\in P$, then
		$u-\tilde u\in P\cap\operatorname{span}\{\mathbf 1\}=\{0\}$, so $u=\tilde u$; hence
		$u\mapsto r(u)$ is injective on $P$.
	\end{proof}
	
	\begin{remark}[Relation to Birch's theorem]\label{rem:birch}
		The bijection $r=\nabla H:P\to\operatorname{ri}B(G)$
		was established by Devriendt via Birch's theorem
		\cite[Theorem 2.10]{Devriendt}.
		Our approach provides a direct proof of injectivity
		through the strict convexity of $H$ on $P$.
		Surjectivity will be recovered in
		Section~\ref{sec:flow-finite} through the
		coercivity of $\bar H$.
	\end{remark}

	\subsection{Constant curvature on regular graphs}\label{subsec:constant-curvature}
	
	A natural question is which graphs admit positive
	conductances that realize constant Ricci--Foster
	curvature. On regular graphs, the weight-independent terms in the curvature formula are constant across all edges. Consequently, constant curvature is equivalent to constant relative resistance, and Foster's theorem fixes the common value to
	\[\bar r=\frac{|V|-1}{|E|}.\] Specializing the characterization of Theorem~\ref{thm:characterization} to
	the point $\bar r\mathbf 1$ gives the explicit criterion below.

    \begin{proposition}[Constant curvature]\label{prop:constant-r}
    	Let $G=(V,E)$ be a finite connected regular graph with
    	$|V|\geq 2$. Constant curvature is equivalent to constant
    	relative resistance, and there exist positive conductances $c$
    	such that $r_e(c)$ is constant over all $e\in E$
    	if and only if
    	\begin{equation}\label{eq:constant-r-density}
    		\frac{|E(\Omega)|}{|\Omega|-1}
    		\leq \frac{|E|}{|V|-1},
    		\qquad 2\leq |\Omega|<|V|,
    	\end{equation}
    	with equality only when $E(\Omega)$ is a union of the
    	edge sets of biconnected components of $G$.
    \end{proposition}
    \begin{proof}
    	By Theorem~\ref{thm:characterization}(iii), the constant
    	vector $\bar r\mathbf 1$, where $\bar r=(|V|-1)/|E|$,
    	is attainable if and only if
    	\begin{equation}\label{eq:edmonds}
    		\bar r|A|\leq |V|-c(A)
    		\qquad\text{for all }A\subseteq E,
    	\end{equation}
    	with equality if and only if $A$ is a union of the
    	edge sets of biconnected components of $G$.
    	
    	\textbf{Necessity.}
    	Suppose that $\bar r\mathbf 1$ is attainable.
    	Fix $\Omega\subsetneq V$ with $2\leq|\Omega|<|V|$
    	and take $A=E(\Omega)$, the edge set of the induced
    	subgraph $G[\Omega]$.
    	The connected components of $(V,E(\Omega))$ are those
    	of $G[\Omega]$ together with the $|V|-|\Omega|$
    	isolated vertices of $V\setminus\Omega$.
    	Thus
    	$c(E(\Omega))=c(G[\Omega])+|V|-|\Omega|$,
    	and applying \eqref{eq:edmonds} yields
    	\[
    	\bar r|E(\Omega)|
    	\leq |V|-c(E(\Omega))
    	=|\Omega|-c(G[\Omega])
    	\leq|\Omega|-1.
    	\]
    	Substituting $\bar r=(|V|-1)/|E|$ gives
    	\eqref{eq:constant-r-density}.
    	Moreover, if equality holds in
    	\eqref{eq:constant-r-density}, then both inequalities
    	in the preceding chain must be equalities.
    	In particular, $G[\Omega]$ is connected and
    	$\bar r|E(\Omega)|=|V|-c(E(\Omega))$.
    	By the equality condition in \eqref{eq:edmonds},
    	$E(\Omega)$ is a union of the edge sets of
    	biconnected components of $G$.
    	
    	\textbf{Sufficiency.}
    	Assume that \eqref{eq:constant-r-density} holds with
    	the stated equality condition.
    	For any $A\subseteq E$, let $\Omega_1,\ldots,\Omega_k$
    	be the vertex sets of the non-isolated connected
    	components of $(V,A)$.
    	Then
    	$c(A)=k+|V|-\sum_{i=1}^{k}|\Omega_i|$, and hence
    	\[
    	|V|-c(A)=\sum_{i=1}^{k}(|\Omega_i|-1).
    	\]
    	Since $|\Omega_i|\geq2$, the density condition gives
    	$|E(\Omega_i)|\leq\bar r^{-1}(|\Omega_i|-1)$
    	whenever $\Omega_i\subsetneq V$.
    	If $\Omega_i=V$, the same inequality holds trivially
    	with equality.
    	Since $A\subseteq\bigcup_{i=1}^{k}E(\Omega_i)$
    	and the vertex sets $\Omega_i$ are pairwise disjoint,
    	we obtain
    	\begin{equation}\label{eq:constant-r-chain}
    		|A|\leq\sum_{i=1}^{k}|E(\Omega_i)|
    		\leq\frac{1}{\bar r}\sum_{i=1}^{k}(|\Omega_i|-1)
    		=\frac{1}{\bar r}(|V|-c(A)).
    	\end{equation}
    	Thus \eqref{eq:edmonds} holds for every $A\subseteq E$.
    	
    	It remains to verify the equality condition.
    	Suppose that $\bar r|A|=|V|-c(A)$.
    	If $A=\varnothing$, the desired conclusion is immediate.
    	Otherwise, both inequalities in
    	\eqref{eq:constant-r-chain} must be equalities.
    	Consequently,
    	\[
    	A=\bigcup_{i=1}^{k}E(\Omega_i),\qquad
    	|E(\Omega_i)|=\frac{1}{\bar r}(|\Omega_i|-1)
    	\quad\text{for every }i=1,\ldots,k.
    	\]
    	If $\Omega_i\subsetneq V$, the assumed equality
    	condition in \eqref{eq:constant-r-density} implies
    	that $E(\Omega_i)$ is a union of the edge sets
    	of biconnected components of $G$.
    	If $\Omega_i=V$, then $E(\Omega_i)=E$,
    	so the same conclusion holds trivially.
    	Therefore $A$ is a union of the edge sets of
    	biconnected components of $G$.
    	
    	Conversely, suppose that
    	$A=\bigcup_{\alpha\in I}E(B_\alpha)$,
    	where $B_1,\ldots,B_s$ are the biconnected components
    	of $G$ and $I\subseteq\{1,\ldots,s\}$.
    	Since the restriction of any spanning tree $T$ of $G$
    	to a biconnected component $B_\alpha$ is a spanning
    	tree of $B_\alpha$, and the graphic rank is additive
    	over biconnected components, we have
    	\[
    	|T\cap A|
    	=\sum_{\alpha\in I}(|V(B_\alpha)|-1)
    	=|V|-c(A).
    	\]
    	By convexity, every $x\in B(G)$ satisfies
    	$\sum_{e\in A}x_e=|V|-c(A)$.
    	On the other hand, $\bar r\mathbf 1$ satisfies the
    	inequalities in \eqref{eq:rel-resist-char},
    	together with $\bar r|E|=|V|-1$,
    	and hence belongs to $B(G)$.
    	Applying the preceding identity to $x=\bar r\mathbf 1$
    	gives $\bar r|A|=|V|-c(A)$.
    	
    	We have therefore shown that \eqref{eq:edmonds} holds
    	for every $A\subseteq E$, with equality if and only if
    	$A$ is a union of the edge sets of biconnected
    	components of $G$.
    	By Theorem~\ref{thm:characterization}, there exist
    	positive conductances $c$ such that $r_e(c)=\bar r$
    	for every $e\in E$.
    \end{proof}

	\begin{corollary}[Rigidity on edge-transitive graphs]\label{cor:rigidity-torus}
		Let $G$ be a finite biconnected graph whose
		automorphism group acts transitively on $E$.
		Then the uniform weight $u\equiv0$ realizes
		$\bar r\mathbf 1$; moreover, every
		$u\in\mathbb R^E$ with $r(u)=\bar r\mathbf 1$
		is a constant vector, by Proposition~\ref{prop:injective}.
	\end{corollary}
	
	\begin{example}[Cycles and the torus]\label{ex:constant-examples}
		The criterion in Proposition~\ref{prop:constant-r}
		is illustrated by the following examples.
		\begin{enumerate}
			\item[(i)] The cycle $C_n$ is a single biconnected component with density
			$\dfrac{|E|}{|V|-1}=\dfrac{n}{n-1}$, so $C_n$ admits the constant curvature
			$\bar K=\dfrac{1}{n}$, realized by the uniform weight.
			\item[(ii)] The torus $\mathbb Z_L^2$ with $L\ge3$ is
			biconnected and edge-transitive, so
			Corollary~\ref{cor:rigidity-torus}
			applies with $\bar r=\dfrac{L^2-1}{2L^2}=\dfrac12(1-\dfrac1{L^2})$. The corresponding constant
			Ricci--Foster curvature is
			\[
			K=\frac14+\frac14-\bar r=\frac12-\frac{L^2-1}{2L^2}=\frac{1}{2L^2}.
			\]
		\end{enumerate}
	\end{example}
	
	\begin{remark}[Necessity of the equality condition]\label{rem:ust}
		The equality condition in Proposition~\ref{prop:constant-r}
		is essential even for biconnected regular graphs.
		Let $G$ be obtained from $K_4$ and $K_{3,3}$ by deleting one
		edge from each and joining the corresponding endpoints
		pairwise. Then $G$ is a biconnected $3$-regular graph with
		$|V|=10$ and $|E|=15$. For $|\Omega|\geq4$, the absence
		of bridges gives
		\[
		\frac{|E(\Omega)|}{|\Omega|-1}
		\leq\frac{3|\Omega|-2}{2(|\Omega|-1)}
		\leq\frac53=\frac{|E|}{|V|-1},
		\]
		while for $|\Omega|=2,3$ the inequality follows from simplicity.
		However, equality holds on the four vertices of the original
		$K_4$, whose induced edge set is not a union of the edge sets
		of biconnected components of $G$. Thus the constant target
		$\bar r=\frac35\mathbf 1_E$ lies on the relative boundary of
		$B(G)$ rather than in its relative interior, and hence cannot
		be realized by any positive conductance.
	\end{remark}

	\section{The prescribed Ricci-Foster flow on finite graphs}\label{sec:flow-finite}
	Throughout this section $G$ is finite and biconnected
	with at least three vertices. 
	
	\subsection{The global flow}\label{subsec:global}
	
	\begin{definition}[Prescribed Ricci-Foster flow]\label{def:flow}
		Let $\bar K\in\mathbb R^E$ be a prescribed curvature, write
		$\bar K_e:=\deg_i^{-1}+\deg_j^{-1}-\bar r_e$ for the edge $e=(i,j)$. The prescribed Ricci-Foster flow in the
		logarithmic variables $u_e=\ln c_e$ is
		\begin{equation}\label{eq:flow}
			\begin{cases}
				\dfrac{du_e}{dt}=K_e(u)-\bar K_e,\\[2mm]
				u_e(0)=u_e^{(0)} .
			\end{cases}
		\end{equation}
		Since $K_e-\bar K_e=-(r_e-\bar r_e)$, this can be expressed through the resistance,
		$\dot u_e=-(r_e-\bar r_e)$. As $r=\nabla H$, the flow is the negative gradient flow
		\[
		\dot u=-\nabla\bar H(u),
		\qquad
		\bar H(u)=H(u)-\sum_{e\in E}\bar r_e u_e .
		\]
	\end{definition}
	
	\begin{proposition}[Existence and uniqueness]\label{prop:existence}
		For any prescribed curvature $\bar K\in\mathbb R^E$ and any initial value $u^{(0)}\in\mathbb R^E$,
		the prescribed Ricci-Foster flow \eqref{eq:flow} admits a unique solution
		$u\in C^1([0,\infty),\mathbb R^E)$ with $u(0)=u^{(0)}$.
	\end{proposition}
	\begin{proof}
		By Proposition~\ref{prop:H-laplacian}(iv), $\sum_f|H_{ef}|\le\frac12$. The Picard--Lindel\"of theorem therefore gives a
		unique local solution, and the global Lipschitz bound rules out finite-time blowup, so the solution
		extends to all $t\ge0$.
	\end{proof}
	
	The following invariance follows immediately from
	Proposition~\ref{prop:Ke-bound}.
	
	\begin{proposition}\label{prop:P-invariant}
		If $\displaystyle\sum_{e\in E}\bar K_e=1$ and $u^{(0)}\in P$, where $P=\{u\in\mathbb R^E:\sum_{e\in E}u_e=0\}$,
		then $P$ is invariant under \eqref{eq:flow}.
	\end{proposition}
	
	The function $\bar H$ of Definition~\ref{def:flow} is strictly convex on $P$: it differs from $H$ by
	the affine term $\sum_e\bar r_eu_e$, and $H$ is strictly convex on $P$ by Theorem~\ref{thm:H-convex}.
	
	\begin{lemma}\label{lem:gradient_flow_convergence}
		Let $P$ be an affine subspace of $\mathbb R^N$
		and let $T_P$ denote its direction subspace.
		Let $H:P\to\mathbb R$ be $C^2$ and strictly convex,
		and assume there exists a critical point
		$u^*\in P$ of $H$, that is,
		$\nabla_P H(u^*)=0$.
		Let $u(t)$ solve the negative gradient flow
		\[
		\dot u(t)=-\nabla_P H(u(t)),
		\qquad u(0)\in P.
		\]
		Then the solution exists globally for all
		$t\ge0$ and $u(t)\to u^*$ as $t\to+\infty$.
	\end{lemma}
	\begin{proof}
		If $\dim T_P=0$ the assertion is trivial; assume $\dim T_P\ge1$.
		
		\emph{Step 1. Coercivity.} Let $S_P=\{v\in T_P:\|v\|=1\}$ be the unit sphere in the direction subspace
		$T_P$. For $v\in S_P$ set $g_v(t)=H(u^*+tv)$. Since
		$g_v'(0)=\langle\nabla_PH(u^*),v\rangle=0$ and strict convexity makes $g_v'$ strictly increasing, we have
		$g_v'(1)>0$. The map $v\mapsto g_v'(1)=\langle\nabla_PH(u^*+v),v\rangle$ is continuous and $S_P$ is
		compact, hence
		\[
		c:=\min_{v\in S_P}g_v'(1)>0.
		\]
		For $t\ge1$, the monotonicity of $g_v'$ and the estimate $g_v(1)\ge g_v(0)=H(u^*)$ yield
		\[
		H(u^*+tv)=g_v(t)=g_v(1)+\int_1^t g_v'(s)\,ds\ge H(u^*)+c(t-1),
		\]
		which is linear growth along every ray. Thus $H$ is coercive on $P$, its sublevel set
		$\{H\le H(u(0))\}\cap P$ is compact and forward invariant, and the orbit $u(t)$ is bounded, exists
		globally, and is precompact.
		
		\emph{Step 2. Vanishing of the gradient.} By the energy identity
		\begin{equation}\label{eq:energy}
			\frac{d}{dt}H(u(t))=-\|\nabla_PH(u(t))\|^2
		\end{equation}
		and the monotone limit $\ell=\lim_{t\to\infty}H(u(t))\ge H(u^*)$, integration over $[0,\infty)$ gives
		\begin{equation}\label{eq:integral}
			\int_0^\infty\|\nabla_PH(u(s))\|^2\,ds=H(u(0))-\ell<\infty .
		\end{equation}
		On a compact convex set
		$K\subseteq P$ containing $\{u(t):t\ge0\}$,
		$\nabla_P H$ is bounded and Lipschitz; consequently
		$\dot u=-\nabla_PH(u)$ is bounded, $u$ is Lipschitz in $t$, and $\varphi(t):=\|\nabla_PH(u(t))\|^2$ is
		uniformly continuous. Since $\varphi$ is integrable by \eqref{eq:integral}, Barbalat's lemma gives
		$\nabla_PH(u(t))\to0$.
		
		\emph{Step 3. Convergence.} Any limit point $u_\infty$ of the precompact orbit satisfies
		$\nabla_PH(u_\infty)=0$, hence is a critical point. Strict convexity forces $u^*$ to be the unique
		critical point. Indeed, a second critical point $w\ne u^*$ would make $s\mapsto H(u^*+s(w-u^*))$ a
		strictly convex function with derivative $0$ at $s=0$ and at $s=1$. Hence $u_\infty=u^*$, and the
		precompact orbit with the single limit point $u^*$ converges to $u^*$.
	\end{proof}

	\begin{theorem}[Attainability]\label{thm:attainability}
		Let $\bar K\in\mathbb R^E$ satisfy $\sum_e\bar K_e=1$, and set
		$\bar r_e=\deg_i^{-1}+\deg_j^{-1}-\bar K_e$.
		The following are equivalent:
		\begin{enumerate}
			\item[(i)] there is $u\in\mathbb R^E$ with
			$K(u)=\bar K$, equivalently $r(u)=\bar r$;
			\item[(ii)] $\bar r\in\operatorname{ri}B(G)$, where
			$B(G)=\operatorname{conv}\{\mathbf 1_T:\ T\ \text{spanning tree}\}$
			is the base polytope of the graphic matroid;
			equivalently, $\bar r$ has the explicit polyhedral characterization
			\eqref{eq:rel-resist-char} of Theorem~\ref{thm:characterization};
			\item[(iii)] $\bar H(u)=H(u)-\sum_e\bar r_eu_e$
			is coercive on $P$;
			\item[(iv)] the flow \eqref{eq:flow} has a critical point.
		\end{enumerate}
	\end{theorem}
	
	\begin{proof}
		By Theorem~\ref{thm:H-convex}, $H$ is strictly convex on $P$.
		
		\emph{(i)$\Leftrightarrow$(ii).}
		This is Theorem~\ref{thm:characterization}.
		
		\emph{(ii)$\Leftrightarrow$(iv).}
		A critical point of \eqref{eq:flow} is a point $u$ with
		$K(u)=\bar K$, equivalently $r(u)=\bar r$;
		by \emph{(i)$\Leftrightarrow$(ii)} such a point exists
		iff $\bar r\in\operatorname{ri}B(G)$.
		
		\emph{(ii)$\Leftrightarrow$(iii).}
		By Proposition~\ref{prop:gradient},
		\[
		\frac{\partial\bar H}{\partial u_e}(u)
		=r_e(u)-\bar r_e.
		\]
		By Foster's theorem and the normalization
		$\sum_e\bar K_e=1$, we have
		\[
		\sum_e r_e(u)=\sum_e\bar r_e=|V|-1.
		\]
		Hence $\nabla\bar H(u)\in P$, so
		$\nabla_P\bar H(u)=\nabla\bar H(u)$ for every $u\in P$.
		Thus a critical point of $\bar H$ on $P$ is exactly
		a solution of $r(u)=\bar r$ in $P$.
		Moreover, by the translation invariance of $r$,
		any solution in $\mathbb R^E$ can be translated into $P$.
		Hence such a critical point exists iff
		$\bar r\in\operatorname{ri}B(G)$ by
		\emph{(ii)$\Leftrightarrow$(iv)}.
		Since $\bar H$ is $C^2$ and strictly convex on $P$,
		a critical point exists iff $\bar H$ is coercive on $P$.
	\end{proof}
	
	We can also prove the coercivity of $\bar H$
	directly using the recession function of $H$.
	\begin{proposition}[Coercivity of $\bar H$]\label{prop:coercivity}
		Let $\bar r\in\operatorname{ri}B(G)$ and $\bar H(u)=H(u)-\bar r\cdot u$. Then $\bar H$ is coercive on $P$.
	\end{proposition}
	\begin{proof}
		Write $v(T):=\langle v,\mathbf 1_T\rangle$. By Lemma~\ref{lem:softmax}, the recession function of $\bar H$ is
		\begin{equation}\label{eq:recession}
			\bar H^{\infty}(v)=\max_T v(T)-\bar r\cdot v.
		\end{equation}
		For every $v\in P\setminus\{0\}$, the strict convexity of $H$ on $P$ ensures that the values $v(T)$ are not all equal, since otherwise $H(tv)$ would be affine in $t$. As $\bar r\in\operatorname{ri}B(G)$ is a strictly positive convex combination of the spanning-tree incidence vectors, we have
		\[
		\min_T v(T)<\bar r\cdot v<\max_T v(T),
		\]
		so $\bar H^{\infty}(v)>0$. If $P=\{0\}$, coercivity is trivial; otherwise, by continuity and compactness,
		\[
		\delta:=\min_{\substack{v\in P\\\|v\|=1}}\bar H^{\infty}(v)>0.
		\]
		By the definition of $H$ and the positive homogeneity of $\bar H^{\infty}$,
		\[
		\bar H(u)\geq\max_T u(T)-\bar r\cdot u
		=\bar H^{\infty}(u)\geq\delta\|u\|,\qquad u\in P.
		\]
		Therefore $\bar H$ is coercive on $P$.
	\end{proof}

	\begin{theorem}[Exponential convergence]\label{thm:exp-convergence}
		Assume that $\bar K$ satisfies the equivalent
		conditions of Theorem~\ref{thm:attainability},
		and let $u^*\in P$ be the unique equilibrium point
		of \eqref{eq:flow} in $P$, that is, $K(u^*)=\bar K$. Let $u(t)$ solve
		\eqref{eq:flow} with $u(0)\in P$. Then there is $\gamma>0$ such that
		\[
		\|u(t)-u^*\|^2\le e^{-2\gamma t}\,\|u(0)-u^*\|^2,
		\]
		where $\gamma=\inf_{u\in\Sigma}\lambda_{\min}\!\bigl(\nabla^2H(u)|_{\mathbf 1^\perp}\bigr)>0$ and
		$\Sigma=\{u\in P:\bar H(u)\le\bar H(u(0))\}$ is the compact sublevel set.
	\end{theorem}
	\begin{proof}
		Since $\bar K$ is attainable, $\bar H$ is strictly convex on $P$ with a unique critical point
		$u^*\in P$, $K(u^*)=\bar K$; Lemma~\ref{lem:gradient_flow_convergence} gives $u(t)\to u^*$.
		
		For the rate, set $W(t)=\tfrac12\|u(t)-u^*\|^2$. As $\dot u=K(u)-\bar K=-\nabla\bar H(u)$ (see
		Definition~\ref{def:flow}) and $\nabla\bar H(u^*)=0$,
		\begin{equation}\label{eq:Wdot}
			\frac{dW}{dt}=(u-u^*)^{\top}\dot u=-(u-u^*)^{\top}\bigl(\nabla\bar H(u)-\nabla\bar H(u^*)\bigr).
		\end{equation}
		Both $u(t)$ and $u^*$ lie in $P$, so $u(t)-u^*\in\mathbf 1^\perp$. Since $\bar K$ is attainable,
		$\bar H$ is coercive on $P$ (Proposition~\ref{prop:coercivity}); hence the sublevel set
		\[
		\Sigma=\{u\in P:\bar H(u)\le\bar H(u(0))\}
		\]
		is compact, and the trajectory stays in $\Sigma$ because $\bar H$ is non-increasing along the flow.
		On $\Sigma$ we have $\nabla^2\bar H|_{\mathbf 1^\perp}=\nabla^2H|_{\mathbf 1^\perp}\succeq\gamma I$.
		Define
		\[
		g(u):=\bar H(u)-\frac{\gamma}{2}\,\|u\|^2 .
		\]
		Since $\bar H$ is convex, the sublevel set $\Sigma$
		is convex. On $\Sigma$,
		\[
		\nabla^2g|_{\mathbf 1^\perp}
		=\nabla^2\bar H|_{\mathbf 1^\perp}-\gamma I
		\succeq0,
		\]
		so $g$ is convex on $\Sigma$. Moreover, both $u(t)$
		and $u^*$ belong to $\Sigma$. By the monotonicity of the gradient of a convex function,
		\[
		\bigl(\nabla g(u)-\nabla g(u^*)\bigr)^{\top}(u-u^*)\ \ge\ 0 .
		\]
		Since $\nabla g=\nabla\bar H-\gamma u$, this is
		\[
		(u-u^*)^{\top}\bigl(\nabla\bar H(u)-\nabla\bar H(u^*)\bigr)\ \ge\ \gamma\,\|u-u^*\|^2 .
		\]
		Substituting into \eqref{eq:Wdot} and using $\|u-u^*\|^2=2W$, we obtain
		\begin{equation}\label{eq:Wineq}
			\frac{dW}{dt}\le-\gamma\,\|u-u^*\|^2=-2\gamma W ,
		\end{equation}
		and Gr\"onwall's inequality yields the estimate.
		
		The positivity of $\gamma$ holds since $\Sigma$ is compact, the map
		$u\mapsto\lambda_{\min}\!\bigl(\nabla^2H(u)|_{\mathbf 1^\perp}\bigr)$ is continuous, and
		$\ker\nabla^2H=\operatorname{span}\{\mathbf 1\}$ (Theorem~\ref{thm:H-convex}); hence the infimum is
		attained and positive.
	\end{proof}
	\begin{example}[A prescribed profile on the $3\times3$ grid]\label{ex:grid-flow}
		Let $G$ be the $3\times3$ grid. Under the uniform weights $\mathbf 1$ the Ricci--Foster curvature is
		\[
		\bar K_e=K_e(\mathbf 1)=
		\begin{cases}
			\dfrac{1}{8}, & e\ \text{is a boundary edge},\\[4pt]
			0, & e\ \text{is an inner edge},
		\end{cases}
		\]
		Since $\sum_e\bar K_e=1$ and $G$ is biconnected,
		$\bar K$ is realized precisely by the uniform weights.
		The flow $\dot u_e=K_e-\bar K_e$ therefore drives
		any initial logarithmic weight to the constant weight
		\[
		u_e^*=\frac{1}{|E|}\sum_{f\in E}u_f(0),
		\qquad e\in E,
		\]
		as illustrated in Figure~\ref{fig:grid2}.
		\begin{figure}[h]
			\centering
			\begin{tikzpicture}[
				scale=1.1,
				vertex/.style={circle, fill=black, minimum size=3.5pt, inner sep=0},
				w/.style={fill=white, inner sep=1.2pt, font=\small}
				]
				
				\begin{scope}
					\draw[black!60, thick]
					(0,0) -- (1,0) -- (2,0)
					(0,1) -- (1,1) -- (2,1)
					(0,2) -- (1,2) -- (2,2)
					(0,0) -- (0,1) -- (0,2)
					(1,0) -- (1,1) -- (1,2)
					(2,0) -- (2,1) -- (2,2);
					\foreach \x in {0,1,2} \foreach \y in {0,1,2} \node[vertex] at (\x,\y) {};
					\node[w] at (0.5,0) {$1$};   \node[w] at (1.5,0) {$0$};
					\node[w] at (0.5,1) {$2$};   \node[w] at (1.5,1) {$0$};
					\node[w] at (0.5,2) {$-1$};  \node[w] at (1.5,2) {$0$};
					\node[w] at (0,0.5) {$0$};   \node[w] at (0,1.5) {$2$};
					\node[w] at (1,0.5) {$0$};   \node[w] at (1,1.5) {$3$};
					\node[w] at (2,0.5) {$0$};   \node[w] at (2,1.5) {$-2$};
					\node[anchor=north] at (1,-0.1) {(a) initial weight $u(0)$};
				\end{scope}
				
				\begin{scope}[xshift=4.6cm]
					\draw[black!60, thick]
					(0,0) -- (1,0) -- (2,0)
					(0,1) -- (1,1) -- (2,1)
					(0,2) -- (1,2) -- (2,2)
					(0,0) -- (0,1) -- (0,2)
					(1,0) -- (1,1) -- (1,2)
					(2,0) -- (2,1) -- (2,2);
					\foreach \x in {0,1,2} \foreach \y in {0,1,2} \node[vertex] at (\x,\y) {};
					\node[w] at (0.5,2) {$0.4167$};
					\node[anchor=north] at (1,-0.1) {(b) each
						$u_e$ converges to $0.4167$};
				\end{scope}
				
				\draw[->, very thick] (2.6,1) -- node[above] {$500$ steps} node[below] {$h=0.2$} (3.9,1);
			\end{tikzpicture}
			\caption{The flow on the $3\times3$ grid with Euler stepping $h=0.2$. After 500 steps, every $u_e$ is close to $0.4167$,
				with an error of order $e^{-10}$ and an observed
				exponential decay rate of approximately $0.09$.}
			\label{fig:grid2}
		\end{figure}
	\end{example}
	\subsection{The frozen-edge flow}\label{subsec:frozen}
	
    Since the curvature $K_e$ is a global functional
    of the weights, it is meaningful to freeze a subset
    of edges while letting the remaining ones evolve.
    Let $\emptyset\ne F\subsetneq E$ be the frozen set
    and $M=E\setminus F$ the free set. Fix the frozen variables
	$u_F:=(u_f)_{f\in F}\in\mathbb R^F$, and write $(v,u_F)\in\mathbb R^E$ for the vector with
	$M$-coordinates $v$ and $F$-coordinates $u_F$; we abbreviate $r(v,u_F):=r((v,u_F))$ and
	$H(v,u_F):=H((v,u_F))$. 
	
	\begin{lemma}[Positive definiteness on the slice]\label{lem:HMM}
		Assume $G$ is biconnected and $\emptyset\ne F\subsetneq E$. Then the principal submatrix
		$H_{MM}=\left(\dfrac{\partial^2H}{\partial u_e\,\partial u_f}\right)_{e,f\in M}$ is positive definite.
	\end{lemma}
	\begin{proof}
		For $v\in\mathbb R^M$ extend to $\tilde v\in\mathbb R^E$ by $\tilde v|_M=v$ and $\tilde v|_F=0$. Then
		$v^{\top}H_{MM}v=\tilde v^{\top}\nabla^2H\,\tilde v\ge0$. If this vanishes, then
		$\tilde v\in\ker\nabla^2H=\operatorname{span}\{\mathbf 1\}$ by Theorem~\ref{thm:H-convex}; as
		$\tilde v_f=0$ for every $f\in F\neq\varnothing$ and $\tilde v=\alpha\mathbf 1$, we get
		$\alpha=\tilde v_f=0$, hence $\tilde v=0$ and $v=0$.
	\end{proof}
	
	\begin{definition}[Frozen-edge flow]\label{def:frozen flow}
		Let $\bar K\in\mathbb R^M$ be a prescribed curvature, let $F\subsetneq E$ be a nonempty frozen set, and
		write $M=E\setminus F$. Freezing the weights $u_f$ for $f\in F$ and letting the remaining weights evolve
		gives the frozen-edge flow
		\begin{equation}\label{eq:frozen flow}
			\begin{cases}
				\dfrac{du_e}{dt}=K_e(u)-\bar K_e, & e\in M,\\[2mm]
				u_f(t)\equiv u_f^{(0)}, & f\in F,\\[2mm]
				u_e(0)=u_e^{(0)}, & e\in M .
			\end{cases}
		\end{equation}
		Writing $\bar r_e=\deg_i^{-1}+\deg_j^{-1}-\bar K_e$ for the associated relative resistance, the flow is the negative gradient flow
		\[
		\dot u_M=K_M-\bar K=-(r_M-\bar r)=-\nabla E_M(u_M),
		\qquad
		E_M(v)=H(v,u_F)-\sum_{e\in M}\bar r_e\,v_e .
		\]
		Since $\nabla^2E_M=H_{MM}\succ0$ (Lemma~\ref{lem:HMM}), $E_M$ is strictly convex; pinning $u_F$ removes
		the scale degeneracy of the all-free flow.
	\end{definition}
	By the same global Lipschitz estimate as in the proof
	of Proposition~\ref{prop:existence}, the frozen-edge
	flow admits a unique global solution for any initial
	free weight.
	\begin{lemma}[Properness of the frozen map]\label{lem:properness-slice}
		Assume $G$ is biconnected and $\emptyset\ne F\subsetneq E$. Then the map
		\[
		\psi:\mathbb R^M\longrightarrow\operatorname{ri}\pi_M(B(G)),
		\qquad \psi(v):=\pi_M r(v,u_F),
		\]
		is proper.
	\end{lemma}
	
	\begin{proof}
		Since $\mathbb R^M$ is finite-dimensional and $\psi$ is continuous, it suffices to show that no sequence escaping to infinity in $\mathbb R^M$ has an image subsequence converging in $\operatorname{ri}\pi_M(B(G))$.
		
		\textbf{Step 1 (reduction to a direction).}
		Suppose, for contradiction, that there exists a sequence $\{v^{(n)}\}\subset\mathbb R^M$ such that
		\[
		\|v^{(n)}\|\to\infty,\qquad
		\psi(v^{(n)})\to\bar r\in\operatorname{ri}\pi_M(B(G)).
		\]
		Set $u^{(n)}:=(v^{(n)},u_F)\in\mathbb R^E$ and $t_n:=\|u^{(n)}\|\to\infty$. By compactness of the unit sphere in $\mathbb R^E$, passing to a subsequence we may assume that $u^{(n)}/t_n\to w$ with $\|w\|=1$. Since the $F$-coordinates are frozen, we have $w_F=\lim_{n\to\infty}u_F/t_n=0$. Thus $w$ is supported on $M$, and there exists $e\in M$ such that $w_e\neq0$.
		
		\textbf{Step 2 (concentration on an exposed face).}
		Write $u^{(n)}=t_nw+z_n$, where $z_n:=u^{(n)}-t_nw$. By the choice of $w$,
		\[
		\frac{\|z_n\|}{t_n}
		=\left\|\frac{u^{(n)}}{t_n}-w\right\|\to0.
		\]
		Hence $z_n=o(t_n)$. Since $r(u^{(n)})\in B(G)$ and $B(G)$ is compact, passing to a further subsequence we may assume that $r(u^{(n)})\to x^*\in B(G)$. By Lemma~\ref{lem:softmax}, every accumulation point of $r(u^{(n)})$ belongs to the face of $B(G)$ exposed by $w$. Consequently,
		\begin{equation}\label{eq:exposed-face}
			\langle w,x^*\rangle=\max_{x\in B(G)}\langle w,x\rangle.
		\end{equation}
		
		\textbf{Step 3 (the exposed face is proper).}
		Choose $e\in M$ with $w_e\neq0$ and any $f\in F$, so that $w_f=0$. By Lemma~\ref{lem:edge-exchange}, there exist spanning trees $T$ and $T'$ such that $\mathbf 1_{T'}-\mathbf 1_T=\mathbf e_e-\mathbf e_f$. It follows that
		\begin{equation}\label{eq:tree-exchange}
			\langle w,\mathbf 1_{T'}-\mathbf 1_T\rangle=w_e-w_f=w_e\neq0.
		\end{equation}
		Since both $\mathbf 1_T$ and $\mathbf 1_{T'}$ belong to $B(G)$, the linear functional $\langle w,\cdot\rangle$ is nonconstant on $B(G)$. Therefore its maximizing set is a proper exposed face of $B(G)$.
		
		\textbf{Step 4 (projection and contradiction).}
		Along the same subsequence, $r(u^{(n)})\to x^*$ and $\psi(v^{(n)})=\pi_M r(u^{(n)})\to\bar r$. By continuity of $\pi_M$, we obtain $\bar r=\pi_M x^*$. Let $\widehat w:=\pi_M w\in\mathbb R^M$. Since $w_F=0$, we have $\langle\widehat w,\pi_M x\rangle=\langle w,x\rangle$ for every $x\in\mathbb R^E$. In particular, by \eqref{eq:tree-exchange},
		\[
		\langle\widehat w,\pi_M\mathbf 1_{T'}-\pi_M\mathbf 1_T\rangle=w_e\neq0.
		\]
		Thus $\langle\widehat w,\cdot\rangle$ is nonconstant on $\pi_M(B(G))$. Moreover, by \eqref{eq:exposed-face},
		\[
		\langle\widehat w,\bar r\rangle=\langle w,x^*\rangle
		=\max_{x\in B(G)}\langle w,x\rangle
		=\max_{y\in\pi_M(B(G))}\langle\widehat w,y\rangle.
		\]
		Therefore $\bar r$ belongs to a proper exposed face of $\pi_M(B(G))$, which is disjoint from its relative interior. This contradicts the assumption that $\bar r\in\operatorname{ri}\pi_M(B(G))$. Hence $\psi$ is proper.
	\end{proof}
	
	\begin{theorem}[Attainability]\label{thm:attainability-slice}
		For $\bar K\in\mathbb R^M $ with $\bar r_e=\deg_i^{-1}+\deg_j^{-1}-\bar K_e$, the following are equivalent:
		\begin{enumerate}
			\item[(i)] there is $v\in\mathbb R^M$ with $r_M(v,u_F)=\bar r$;
			\item[(ii)] $\bar r\in\operatorname{ri}\pi_M(B(G))$, where $\pi_M$ is the projection onto the
			$M$-coordinates and $B(G)$ is the graphic-matroid base polytope;
			\item[(iii)] there is $r\in\operatorname{ri}B(G)$ with $r_M=\bar r$;
			\item[(iv)] $E_M$ is coercive on $\mathbb R^M$.
		\end{enumerate}
	\end{theorem}
	\begin{proof}
		Define $\psi(v):=\pi_M\,r(v,u_F)=r_M(v,u_F)$.
		
		\emph{(i)$\Leftrightarrow$(ii).}
		For every $v\in\mathbb R^M$, since all spanning trees have
		strictly positive probability under $\mu_{(v,u_F)}$, we have
		\[
		r(v,u_F)\in\operatorname{ri}B(G).
		\]
		Consequently,
		\[
		\psi(\mathbb R^M)
		\subseteq\pi_M(\operatorname{ri}B(G))
		=\operatorname{ri}\pi_M(B(G)).
		\]
		
		By Lemma~\ref{lem:HMM},
		\[
		D\psi(v)=H_{MM}(v,u_F)\succ0,
		\qquad v\in\mathbb R^M.
		\]
		Thus, by the inverse function theorem, $\psi$ is a local
		diffeomorphism, and hence its image
		$\Omega:=\psi(\mathbb R^M)$ is open in $\mathbb R^M$.
		
		By Lemma~\ref{lem:properness-slice}, $\psi$ is proper into
		$\operatorname{ri}\pi_M(B(G))$. Therefore $\Omega$ is
		relatively closed in $\operatorname{ri}\pi_M(B(G))$.
		Indeed, if $y_n=\psi(v_n)\in\Omega$ and
		$y_n\to y\in\operatorname{ri}\pi_M(B(G))$, then
		\[
		K:=\{y\}\cup\{y_n:n\geq1\}
		\]
		is compact. Properness implies that $\psi^{-1}(K)$ is
		compact, so a subsequence of $\{v_n\}$ converges to some
		$v\in\mathbb R^M$. By continuity,
		\[
		\psi(v)=\lim_{k\to\infty}\psi(v_{n_k})=y,
		\]
		and hence $y\in\Omega$.
		
		Since $\operatorname{ri}\pi_M(B(G))$ is convex and therefore
		connected, and $\Omega$ is nonempty, open and relatively
		closed therein, we conclude that
		\[
		\Omega=\operatorname{ri}\pi_M(B(G)).
		\]
		Consequently, we have established that
		\[
		\psi(\mathbb R^M)
		=
		\operatorname{ri}\pi_M(B(G)).
		\]
		Therefore, for any $\bar r\in\mathbb R^M$,
		\[
		\begin{aligned}
			\exists v\in\mathbb R^M:\ 
			r_M(v,u_F)=\bar r
			&\iff \bar r\in\psi(\mathbb R^M)\\
			&\iff \bar r\in\operatorname{ri}\pi_M(B(G)).
		\end{aligned}
		\]
		This proves $(i)\Leftrightarrow(ii)$. Moreover, since $\psi$ is the gradient of the strictly
		convex function $H(\cdot,u_F)$, it is injective.
		Together with surjectivity and the inverse function
		theorem, this shows that $\psi$ is a global
		diffeomorphism onto $\operatorname{ri}\pi_M(B(G))$.
		
		\emph{(ii)$\Leftrightarrow$(iii).} This is the identity
		$\pi_M(\operatorname{ri}B(G))=\operatorname{ri}\pi_M(B(G))$ \cite[Thm.~6.6]{Rockafellar}.
		
		\emph{(iii)$\Leftrightarrow$(iv).} By definition of $E_M$,
		\[
		\nabla E_M(v)=r_M(v,u_F)-\bar r .
		\]
		Hence $\nabla E_M$ vanishes at $v$ iff $r_M(v,u_F)=\bar r$, i.e.\ iff (i), equivalently iff (iii). Since
		$E_M$ is $C^2$ and strictly convex, it has a critical point iff it is coercive; this gives
		(iii)$\Leftrightarrow$(iv).
	\end{proof}
	
	\begin{theorem}[Exponential convergence, slice form]\label{thm:exp-slice}
		Assume $\bar r\in\operatorname{ri}\pi_M(B(G))$ and let $v^*\in\mathbb R^M$ be the unique equilibrium
		point, that is, $r_M(v^*,u_F)=\bar r$. Let $u_M(t)$ solve \eqref{eq:frozen flow}. Then there is a
		constant $\gamma_M>0$ such that
		\[
		\|u_M(t)-v^*\|^2\le e^{-2\gamma_M t}\,\|u_M(0)-v^*\|^2,
		\]
		where $\gamma_M=\inf_{v\in\Sigma_M}\lambda_{\min}\!\bigl(H_{MM}(v,u_F)\bigr)>0$ and
		$\Sigma_M=\{v\in\mathbb R^M:E_M(v)\le E_M(u_M(0))\}$ is the compact sublevel set.
	\end{theorem}
	\begin{proof}
		Since $\bar r\in\operatorname{ri}\pi_M(B(G))$, the strictly convex function $E_M$ has a unique
		minimizer $v^*\in\mathbb R^M$ with $r_M(v^*,u_F)=\bar r$ (Theorem~\ref{thm:attainability-slice}).
		
		Set $W(t)=\tfrac12\|u_M(t)-v^*\|^2$. As $\dot u_M=-\nabla E_M(u_M)$ (Definition~\ref{def:frozen
			flow}) and $\nabla E_M(v^*)=0$,
		\begin{equation}\label{eq:Wdot-slice}
			\frac{dW}{dt}=(u_M-v^*)^{\top}\dot u_M=-(u_M-v^*)^{\top}\bigl(\nabla E_M(u_M)-\nabla E_M(v^*)\bigr).
		\end{equation}
		Since $E_M$ is coercive, the sublevel set
		\[
		\Sigma_M=\{v\in\mathbb R^M:E_M(v)\le E_M(u_M(0))\}
		\]
		is compact, and it is invariant because $E_M$ is non-increasing along the flow. On $\Sigma_M$,
		$\nabla^2E_M=H_{MM}\succeq\gamma_M I$. Define
		\[
		g(v):=E_M(v)-\frac{\gamma_M}{2}\,\|v\|^2 .
		\]
		Since $E_M$ is convex, the sublevel set $\Sigma_M$
		is convex. On $\Sigma_M$,
		\[
		\nabla^2g=H_{MM}-\gamma_M I\succeq0,
		\]
		so $g$ is convex on $\Sigma_M$. Moreover, both
		$u_M(t)$ and $v^*$ belong to $\Sigma_M$, since
		$v^*$ is the minimizer of $E_M$.
		By the monotonicity of the gradient of a
		convex function,
		\[
		\bigl(\nabla g(u_M)-\nabla g(v^*)\bigr)^{\top}(u_M-v^*)\ \ge\ 0 .
		\]
		Since $\nabla g=\nabla E_M-\gamma_M v$, this is
		\[
		(u_M-v^*)^{\top}\bigl(\nabla E_M(u_M)-\nabla E_M(v^*)\bigr)\ \ge\ \gamma_M\,\|u_M-v^*\|^2 .
		\]
		Substituting into \eqref{eq:Wdot-slice} and using $\|u_M-v^*\|^2=2W$, we obtain
		\begin{equation}\label{eq:Wineq-slice}
			\frac{dW}{dt}\le-\gamma_M\,\|u_M-v^*\|^2=-2\gamma_M W ,
		\end{equation}
		and Gr\"onwall's inequality yields the estimate.
		
		The positivity of $\gamma_M$ holds since $\Sigma_M$ is compact, $H_{MM}(v,u_F)\succ0$ for every $v$, and
		$v\mapsto\lambda_{\min}\!\bigl(H_{MM}(v,u_F)\bigr)$ is continuous.
	\end{proof}

	\begin{example}[$3\times3$ grid: frozen boundary, free spokes]\label{ex:grid3}
		Let $G$ be the $3\times3$ grid. In Figure~\ref{fig:grid3} the frozen set $F$ is
		blue and the free set $M$ is black. Notice that reachability depends only on the free set $M$, not on the frozen values.
		
		\begin{itemize}
			\item \textbf{Reachable, non-uniform.} Pick an arbitrary non-uniform free weight
			$c_M=(2,0.5,1.5,0.7)$, as in Figure~\ref{fig:grid3}(b), and prescribe the curvature it induces
			\[
			\bar K=K_M(c_M,c_F)\approx(-0.1563,\,0.1770,\,-0.0964,\,0.0911).
			\]
			Starting \eqref{eq:frozen flow} from the uniform
			weight $c_M\equiv1$ then inverts the prescription
			$\bar K$ and recovers $c_M=(2,0.5,1.5,0.7)$
			up to a numerical error of order $e^{-11}$,
			with an observed exponential decay rate of
			approximately $0.17$.
			
			\item \textbf{Independence of the frozen value.} For the same target $\bar K$ and frozen weights
			$c_F\equiv\lambda$ with $\lambda\in\{0.5,1,4\}$, the flow converges to
			$c_M=\lambda\,(2,0.5,1.5,0.7)$; the solution rescales with $c_F$ while $\bar K$ is unchanged. Thus
			reachability depends on $M$ but not on the frozen values, in agreement with
			Theorem~\ref{thm:attainability-slice}.
		\end{itemize}
	    \begin{figure}[h]
	    	\centering
	    	\begin{tikzpicture}[
	    		scale=1.3,
	    		vertex/.style={circle, fill=black, minimum size=3.5pt, inner sep=0},
	    		w/.style={fill=white, inner sep=1.5pt, font=\normalsize}
	    		]
	    		
	    		\begin{scope}
	    			\draw[blue, very thick]
	    			(0,0) -- (1,0) -- (2,0)
	    			(0,2) -- (1,2) -- (2,2)
	    			(0,0) -- (0,1) -- (0,2)
	    			(2,0) -- (2,1) -- (2,2);
	    			\draw[black!80, very thick]
	    			(0,1) -- (1,1) -- (2,1)
	    			(1,0) -- (1,1) -- (1,2);
	    			\foreach \x in {0,1,2} \foreach \y in {0,1,2} \node[vertex] at (\x,\y) {};
	    			\node[w] at (0.5,1) {$1$};
	    			\node[w] at (1.5,1) {$1$};
	    			\node[w] at (1,0.5) {$1$};
	    			\node[w] at (1,1.5) {$1$};
	    			\node[anchor=north] at (1,-0.15) {(a) initial $c_M\equiv1$};
	    		\end{scope}
	    		
	    		\begin{scope}[xshift=4.6cm]
	    			\draw[blue, very thick]
	    			(0,0) -- (1,0) -- (2,0)
	    			(0,2) -- (1,2) -- (2,2)
	    			(0,0) -- (0,1) -- (0,2)
	    			(2,0) -- (2,1) -- (2,2);
	    			\draw[black!80, very thick]
	    			(0,1) -- (1,1) -- (2,1)
	    			(1,0) -- (1,1) -- (1,2);
	    			\foreach \x in {0,1,2} \foreach \y in {0,1,2} \node[vertex] at (\x,\y) {};
	    			\node[w] at (0.5,1) {$2$};
	    			\node[w] at (1.5,1) {$0.5$};
	    			\node[w] at (1,0.5) {$1.5$};
	    			\node[w] at (1,1.5) {$0.7$};
	    			\node[anchor=north] at (1,-0.15) {(b) converged $c_M=(2,\,0.5,\,1.5,\,0.7)$};
	    		\end{scope}
	    		
	    		\draw[->, very thick] (2.6,1) -- node[above] {$300$ steps} node[below] {$h=0.2$} (3.9,1);
	    		
	    	\end{tikzpicture}
	    	\caption{The frozen-edge flow on the $3\times3$ grid with frozen boundary $F$ (blue, held at
	    		weight $1$) and free spokes $M$ (black).}
	    	\label{fig:grid3}
	    \end{figure}
	\end{example}

	\par\medskip
\noindent\textbf{Acknowledgements.}
We thank Dr. Haohang Zhang for helpful discussions and suggestions.
B. Hua is supported by NSFC grant no.~12371056. 

\par\medskip
\noindent\textbf{Statement of AI Use.}
  ChatGPT was used as a supporting tool for English-language editing. The authors take full responsibility for the
 content.

	
	\printbibliography

\end{document}